\documentclass[a4paper,reqno,10pt]{amsart}
\usepackage{amsmath}
\usepackage{amsthm}
\usepackage{amssymb}
\usepackage[foot]{amsaddr}
\usepackage{amsfonts}
\usepackage{mathtools}
\usepackage{enumitem}
\newtheorem{theo}{Theorem}[section]
\newtheorem{defi}[theo]{Definition}
\newtheorem{lem}[theo]{Lemma}
\newtheorem{cor}[theo]{Corollary}
\newtheorem{prop}[theo]{Proposition}

\newtheorem{rem}[theo]{Remark}
\newtheorem*{claim}{Claim}
\usepackage{type1cm} 
\usepackage{multicol} 
\usepackage{pdfpages} 
\usepackage[hidelinks, colorlinks=true, linkcolor=blue,urlcolor=blue, citecolor=blue]{hyperref}
\usepackage{ascmac}
\def\proofname{Proof}
\renewcommand{\proofname}{Proof}
\makeatletter
\renewenvironment{proof}[1][\proofname]{\par
  \pushQED{\qed}
  \normalfont \topsep6\p@\@plus6\p@\relax
  \trivlist
  \item\relax
  {\bfseries #1\@addpunct{.}}\hspace\labelsep\ignorespaces}{\popQED\endtrivlist\@endpefalse}
\makeatother
\numberwithin{equation}{section}
\def\del#1#2{\frac{\partial #1}{\partial #2}} 
\title{Regularity of Viscosity Solutions to Fully Nonlinear Elliptic Transmission Problems with Distinct Operators}
\author{Taiyo Hayashi \and Kazuhiro Takimoto${}^{1}$}
\address{Department of Mathematics, Graduate School of Advanced
Science and Technology, Hiroshima University, 1-3-1 Kagamiyama, Higashi-Hiroshima city, Hiroshima 739-8526, Japan}
\address{${}^1$Corresponding author.}
\email{m252107@hiroshima-u.ac.jp}
\email{ktakimoto@hiroshima-u.ac.jp}
\date{}
\begin{document}
\markboth{T. Hayashi and K. Takimoto}{Regularity of Viscosity Solutions to Elliptic Transmission Problems with Distinct Operators}
\vspace{-3mm}
\begin{abstract}
    In this paper, we study fully nonlinear elliptic transmission problems governed by two distinct quasiconcave operators $F^+$ and $F^-$. We suppose that $F^\pm$ are uniformly elliptic and satisfy an operator proximity condition. This allows us to overcome the conventional limitation of using a single operator across subdomains. Under these assumptions, we establish both pointwise $C^{2,\beta}$ regularity at boundary points and global $C^{2,\beta}$ estimates up to the interface for bounded viscosity solutions. Our proof is based on flat-interface approximation techniques and an inductive scaling argument, which are inspired by the previous work of Soria-Carro and Stinga.
\end{abstract}
\maketitle
\vspace{3mm}
\section{Introduction}
In this paper, we consider the regularity of viscosity solutions to the following transmission problem in the unit ball $B_1$ of $\mathbb{R}^n$, $n\ge2$:
\begin{equation} \label{eq:TP}
    \begin{cases}
        F^\pm(D^2u)=f^\pm & \text{in }\Omega^\pm:=\{x\in B_1\mid \pm(x_n-\psi(x'))>0\}, \\ u_\nu^+-u_\nu^-=g & \text{on }\Gamma:=\{x\in B_1 \mid x_n=\psi(x')\}.
    \end{cases}
\end{equation} Here $u\in C(B_1)$ and $u^\pm=u|_{\overline{\Omega^\pm}}$. The interface $\Gamma$ is given by the graph of a function $\psi:\mathbb{R}^{n-1}\to\mathbb{R}$, $\nu$ stands for the unit normal vector pointing into $\Omega^+$, and $u_\nu^\pm$ denotes the derivatives of $u^\pm$ in the direction $\nu$. \par
Transmission problems for partial differential equations arise naturally in various physical and engineering applications, where the governing physical properties have sudden jumps across a phase interface. The mathematical study of such problems involves analyzing differential equations defined on complementary subdomains, coupled via non-smooth transmission conditions across a geometric boundary, and such problems have been studied for several decades. \par
The regularity theory for fully nonlinear elliptic equations of the form $F(D^2u)=f$ was systematically established by Caffarelli and Cabré \cite{CC}. The viscosity solution approach to transmission problems has started in the 2010s. In the context of interface problems, \cite{SCS} and \cite{RB} are pioneering results on which our study is based. Soria-Carro and Stinga \cite{SCS} established the framework of viscosity solutions to fully nonlinear transmission problems and proved $C^{2,\beta}$ regularity of viscosity solutions up to the interface for concave operators. Ricarte, Barroso and Tavares \cite{RB} obtained the same results for quasiconcave operators or operators with small ellipticity aperture conditions. Their results are motivated by Goffi's work \cite{AG} and the work of da Silva and Santos \cite{SS}, in which they showed that those operators have the interior $C^{2,\beta}$ regularity.
However, they assume that $F^+=F^-$ in both \cite{SCS} and \cite{RB}, and there are few results on establishing pointwise and global $C^{2,\beta}$ regularity up to the interface for two distinct operators $F^+$ and $F^-$. Therefore, the main purpose of this paper is to prove that bounded viscosity solutions to \eqref{eq:TP} have $C^{2,\beta}$ estimates up to the interface for quasiconcave operators that differ across the subdomains. By introducing the operator proximity condition
\[ \sup_{M \in \mathbb{S}^n, M \neq 0} \frac{|F^+(M) - F^-(M)|}{\|M\|} \le \delta_1,\]
we overcome the limitation of requiring that two operators are the same. Although the above condition was first introduced in \cite{SCS} when they obtained $C^{1,\alpha}$ estimates, Jesus and Soria-Carro \cite{JSC} succeeded in removing the condition for parabolic problems. In our study, this condition plays an important role to approximate \eqref{eq:TP} by flat interface problems. \par
Finally, we expect that our results will serve as a useful component for several future developments. Since physical phase interfaces are generally governed by different equations across subdomains, establishing the regularity of solutions for two distinct operators is meaningful. In the compactness and improvement of flatness framework for free boundary problems established by De Silva \cite{DS}, fixed interface problems with distinct operators naturally arise as limit profiles. This method has been applied to free transmission problems in \cite{KSC} for instance. Therefore, extending the regularity theory to two distinct operators provides an important ingredient for analyzing two-phase free boundary problems, as well as for developing its parabolic counterpart.

\subsection{Main results and assumptions}
For a given $F:\mathbb{S}^n\to\mathbb{R}$, we say $F\in\mathcal{E}(\lambda,\Lambda)$ if $F$ satisfies
\begin{equation} \label{eq:UE}
    \lambda\|N\|\le F(M+N)-F(M)\le \Lambda\|N\|
\end{equation}
for any $M,N\in\mathbb{S}^n$ with $N\ge0$, and we say $F$ is a quasiconcave operator if $F$ satisfies
\[ F(tM+(1-t)N)\ge \min\{F(M),F(N)\},\quad t\in[0,1],\]
for any $M,N\in\mathbb{S}^n$. Moreover, we set
\begin{equation}
    \mathbb{F}:=\{ F\in\mathcal{E}(\lambda,\Lambda)\mid F\text{ is a quasiconcave operator}\}.
\end{equation}
Throughout this paper, we only consider $F^\pm\in\mathbb{F}$. It was proved in \cite[Theorem 4.1]{AG} that quasiconcave operators have interior $C^{2,\alpha}$ estimates. That is,
\begin{enumerate}
    \item[(IR)]  Let $v$ be a bounded viscosity solution to $F^\pm(D^2v)=0 \text{ in }B_1$. Then,  $v\in C^{2,\alpha^\pm}(\overline{B_{1/2}})$ and\[ \|v\|_{C^{2,\alpha^\pm}(\overline{B_{1/2}})}\le C(n,\lambda,\Lambda,\alpha^\pm,\|v\|_{L^\infty(B_1)}). \]
\end{enumerate}
In the sequel, we set $\alpha=\min\{\alpha^+,\alpha^-\}$.
Moreover, we always assume the following conditions.
\begin{enumerate}
    \item[(A1)] $F^\pm(0)=0$, $f^+(0)=f^-(0)=0$, $\psi(0)=0$.
    \item[(A2)] $f^\pm\in C^{0,\alpha}(\overline{\Omega^\pm})$, $g\in C^{1,\alpha}(\Gamma)$, and $\psi\in C^{2,\alpha}(\overline{B_1'})$.
    \item[(A3)] $|g(0)|\|D^2_{x'}\psi(0)\|=0$.
\end{enumerate}

Our main results are as follows.
\begin{theo} \label{theo:main}
    Suppose (A1), (A2), (A3), and $F^\pm\in\mathbb{F}$. Let $\delta_1>0$ be the constant given by Lemma \ref{lem:osc} and let $\beta\in(0,\alpha)$. If $F^+$ and $F^-$ satisfy the operator proximity condition
    \begin{equation} \label{eq:proximity}
    \sup_{\substack{M\in\mathbb{S}^n \\ M\neq0}}\frac{|F^+(M)-F^-(M)|}{\|M\|}\le\delta_1, \end{equation}
    then a bounded viscosity solution $u\in C(B_1)$ to (\ref{eq:TP}) satisfies $u^\pm\in C^{2,\beta}(0)$. That is, there exist quadratic polynomials $P^\pm$ such that
    \[ \|u^\pm-P^\pm\|_{L^\infty(\Omega^\pm_r)}\le Cr^{2+\beta} \]
    for small $r>0$, where $C>0$ depends on $n$, $\lambda$, $\Lambda$, $\alpha$, $\beta$, $[\psi]_{C^{2,\alpha}(0)}$, $\|D^2_{x'}\psi(0)\|$, $[f^\pm]_{C^{0,\alpha}(0)}$, $\|g\|_{C^{1,\alpha}(\Gamma)}$, and $\|u\|_{L^\infty(B_1)}$.
\end{theo}
If we add the following assumptions:
\begin{enumerate}
    \item[(A3')] $\displaystyle \sup_{x'\in B_1'}|g(x',\psi(x')|\|D^2_{x'}\psi(x')\|=0$,
    \item[(A4)] $f^+=f^- \text{ on }\Gamma$,
\end{enumerate}
then we obtain the following corollary.
\begin{cor} \label{cor:loc}
    Suppose (A1), (A2), (A3'), (A4), and $F^\pm\in \mathbb{F}$. Let $\delta_1>0$ be the constant given by Lemma \ref{lem:osc} and let $\beta\in(0,\alpha)$. If $F^\pm$ satisfy (\ref{eq:proximity}), then a bounded viscosity solution $u\in C(B_1)$ to (\ref{eq:TP}) satisfies $u^\pm\in C^{2,\beta}(\overline{\Omega^\pm_{1/2}})$.
\end{cor}
\begin{rem}
    The operator proximity condition \eqref{eq:proximity} is not removable in our approach. This is because no matter what change of variables is applied, the proximity is invariant.
\end{rem}
We give an example of operators that satisfy \eqref{eq:proximity} in the case of $\delta_1=1$. Let $\lambda$ and $\Lambda$ be constants satisfying $\Lambda-\lambda\le\frac{1}{n}$, and we set
\[ F^+(M)=\mathcal{M}^-(M),\quad F^-(M)=\lambda\text{Tr}(M), \]
where $\mathcal{M}^-$ stands for Pucci's extremal operator with ellipticity constants $\lambda$, $\Lambda$. Indeed, we see 
\[ |F^+(M)-F^-(M)|=\left|(\Lambda-\lambda)\sum_{e_i<0}e_i\right|\le\frac{1}{n}\cdot n\|M\|=\|M\|,\]
and thus 
\[ \sup_{\substack{M\in\mathbb{S}^n \\ M\neq0}}\frac{|F^+(M)-F^-(M)|}{\|M\|}\le1=\delta_1. \]
This paper is organized as follows.
\begin{itemize}
    \item In Section 2, we introduce some function spaces and definitions of viscosity solutions. In addition, we summarize the known results.
    \item In Section 3, we consider approximating \eqref{eq:TP} with transmission problems with flat interfaces.
    \item In Section 4, we give the proof of Theorem \ref{theo:main}.
\end{itemize}

\subsection{Notations}
We use these notations in this paper. Anything else will be defined as needed.
\begin{itemize}
    \item $x=(x',x_n)\in\mathbb{R}^n$, where $x'\in \mathbb{R}^{n-1}$ and $x_n\in\mathbb{R}$.
    \item $ B_r(x_0)=\{x\in\mathbb{R}^n\mid |x-x_0|<r\}$, $B_r=B_r(0)$.
    \item $B_r':=\{x'\in\mathbb{R}^{n-1}\mid |x'|<r\}$.
    \item $B_r^\pm:=\{x\in B_r\mid \pm x_n>0\}$.
    \item $\Omega_r^\pm:=\Omega^\pm\cap B_r$.
    \item $\Gamma_r:=\Gamma\cap B_r$.
    \item $\nabla:=(\del{}{x_1},\cdots,\del{}{x_n})$, $\nabla':=(\del{}{x_1},\cdots, \del{}{x_{n-1}})$.
    \item $D^2=(\del{^2}{x_i\partial x_j})_{ij}$.
    \item $\mathbb{S}^n=\{A\in \mathbb{R}^{n\times n}\mid A\text{ is a symmetric matrix}\}$.
    \item $\|M\|=\max\{|e_i|\mid e_i\text{ is an eigenvalue of the matrix } M\in\mathbb{S}^n\}$.
    \item $C(\cdot)$ stands for a constant depending on quantities appearing in the parentheses.
\end{itemize}

\section{Preliminaries}
\subsection{Function spaces}
Let $\Omega\subset \mathbb{R}^n$ be a domain and we denote by $C(\Omega)$ the set of all continuous functions in $\Omega$. Given $\alpha\in(0,1]$, we define $C^{k,\alpha}(\overline{\Omega})$ as the set of all functions $f\in C(\overline{\Omega})$ such that
\[ \|f\|_{C^{k,\alpha}(\overline{\Omega})}:=\sum_{j=0}^k\|D^jf\|_{L^\infty(\Omega)}+[D^kf]_{C^{0,\alpha}(\overline{\Omega})}<\infty, \]
where the $\alpha$-H\"{o}lder seminorm is given by
\[ [f]_{C^{0,\alpha}(\overline{\Omega})}:=\sup_{\substack{x,y\in\overline{\Omega}\\ x\neq y}}\frac{|f(x)-f(y)|}{|x-y|^\alpha}. \]
We often say $f\in C^{k,\alpha}(0)$ if there exists a $k$-th order polynomial $P$ such that
\[ \|f-P\|_{L^\infty(B_r)}\le Cr^{k+\alpha} \]
for small $r>0$. For any $x_0\in\Omega$, we say $f\in C^{k,\alpha}(x_0)$ if $f(\cdot+x_0)\in C^{k.\alpha}(0)$. \par
In the proof of Lemma \ref{lem:app2}, we use $\|\cdot\|_{C^{-1,\alpha}(x_0)}$. We say $f\in C^{-1,\alpha}(x_0)$ if there exist constants $K>0$ and $r_0>0$ such that
\begin{equation} \label{eq:-1alpha}
    \left( \frac{1}{|\Omega\cap B_r(x_0)|}\int_{\Omega\cap B_r(x_0)}|f|^n\:dx \right)^\frac{1}{n}\le Kr^{-1+\alpha}
\end{equation} for all $r\in(0,r_0)$, and we define
\[ \|f\|_{C^{-1,\alpha}(x_0)}=\inf\{K\mid \text{\eqref{eq:-1alpha} holds.}\}. \]
Moreover, we say $f\in C^{-1,\alpha}(\overline{\Omega})$ if
\[ \|f\|_{C^{-1,\alpha}(\overline{\Omega})}=\sup_{x\in\Omega}\|f\|_{C^{-1,\alpha}(x)}<\infty. \]
\begin{rem}
    If $f\in C^{0,\alpha}(\overline{\Omega})$, then $f\in C^{-1,\alpha}(\overline{\Omega})$. Indeed, for any $x_0\in\overline{\Omega}$ and $0<r<1$,
    \begin{align*}
        &\left( \frac{1}{|\Omega\cap B_r(x_0)|}\int_{\Omega\cap B_r(x_0)}|f|^n\:dx \right)^\frac{1}{n} \\
        &\hspace{2cm}\le\left( \frac{1}{|\Omega\cap B_r(x_0)|}\int_{\Omega\cap B_r(x_0)} \|f\|_{L^\infty(\Omega)}^n\:dx \right)^\frac{1}{n} \\
        &\hspace{2cm}=\|f\|_{L^\infty(\Omega)} \le\|f\|_{L^\infty(\Omega)}r^{-1+\alpha}.
    \end{align*}
    In particular, since we assume $f^\pm(0)=0$ and $f^\pm\in C^{0,\alpha}(\overline{\Omega^\pm})$ in Theorem \ref{theo:main}, we can also estimate
    \begin{align*}
        \left( \frac{1}{|\Omega\cap B_r|}\int_{\Omega\cap B_r}|f^\pm|^n\:dx \right)^\frac{1}{n} &=\left( \frac{1}{|\Omega\cap B_r|}\int_{\Omega\cap B_r} |f^\pm-f^\pm(0)|^n\:dx \right)^\frac{1}{n} \\
        &\le[f^\pm]_{C^{0,\alpha}(0)}r^\alpha\le[f^\pm]_{C^{0,\alpha}(0)}r^{-1+\alpha}
    \end{align*}
    for $r\in(0,1)$.
\end{rem}

\subsection{Viscosity solutions}
We define the class of appropriate weak solutions to (\ref{eq:TP}).
\begin{defi} \label{defi:vis}
    We say that an upper semicontinuous (resp. a lower semicontinuous) function $u$ is a viscosity subsolution (resp. supersolution) to \eqref{eq:TP} if the following hold.
    \begin{itemize}
        \item If $x_0\in \Omega^\pm$ and $\phi\in C^2(B_\rho(x_0))$ touches $u$ from above (resp. below) at $x_0$, then
        \[ F^\pm(D^2\phi(x_0))\ge f^\pm(x_0)\quad (\text{resp. }F^\pm(D^2(\phi(x_0))\le f^\pm(x_0)). \]
        \item If $x_0\in\Gamma$ and $\phi\in C^1(\overline{\Omega^+}\cap B_\rho(x_0))\cap C^1(\overline{\Omega^-}\cap B_\rho(x_0))$ touches $u$ from above (resp. below) at $x_0$, then
        \[ \phi_\nu^+(x_0)-\phi_\nu^-(x_0)\ge g(x_0) \quad (\text{resp. }\phi_\nu^+(x_0)-\phi_\nu^-(x_0)\le g(x_0)). \]
    \end{itemize}
    Moreover, we call $u$ a viscosity solution to \eqref{eq:TP} if it is a viscosity subsolution and a viscosity supersolution to \eqref{eq:TP}.
\end{defi}
In particular, when $\Gamma=\{x_n=0\}$, the following proposition is known.
\begin{prop}[\cite{SCS}] \label{prop:vis}
    The second condition in Definition \ref{defi:vis} can be replaced by the following statement.
    \begin{itemize}
        \item If $x_0\in \Gamma$ and $\phi\in C^2(\overline{B_\rho^+(x_0)})\cap C^2(\overline{B_\rho^-(x_0)})$ touches $u$ from above (resp. below) at $x_0$, then
        \begin{gather*} 
        F^\pm(D^2\phi(x_0))\ge f^\pm(x_0)\quad \text{or}\quad \phi_{x_n}^+(x_0)-\phi_{x_n}^-(x_0)\ge g(x_0), \\
        (\text{resp. }F^\pm(D^2\phi(x_0)\le f^\pm(x_0)\quad \text{or}\quad \phi_{x_n}^+(x_0)-\phi_{x_n}^-(x_0)\le g(x_0)).
        \end{gather*}
    \end{itemize}
\end{prop}
In addition, we define Pucci's extremal operators as
\[ \mathcal{M}^\pm(M)=\Lambda\sum_{\pm e_i>0}e_i+\lambda\sum_{\pm e_i<0}e_i, \]
and we use them to introduce proper classes.
\begin{defi}
    We denote by $\underline{\mathcal{S}}(\lambda,\Lambda,f)$ and $\overline{\mathcal{S}}(\lambda,\Lambda,f)$ the sets of all functions that satisfy
    \[ \mathcal{M}^+(D^2u)\ge f\quad\text{and}\quad \mathcal{M}^-(D^2u)\le f \]
    in the viscosity sense respectively. Moreover, we define
    \begin{align*}
        \mathcal{S}(\lambda,\Lambda,f)&:=\overline{\mathcal{S}}(\lambda,\Lambda,f)\cap \underline{\mathcal{S}}(\lambda,\Lambda,f), \\
        \mathcal{S}^*(\lambda,\Lambda,f)&:=\overline{\mathcal{S}}(\lambda,\Lambda,|f|)\cap\underline{\mathcal{S}}(\lambda,\Lambda,-|f|).
    \end{align*}
\end{defi}

\subsection{Regularity results}
Regarding transmission problems, many results are known about the regularity of viscosity solutions.

\begin{theo}[The ABP estimate]
    Let $u$ be a viscosity solution to \eqref{eq:TP}. Then
    \[ \|u\|_{L^\infty(B_1)}\le\|u\|_{L^\infty(\partial B_1)}+C(\|g\|_{L^\infty(\Gamma)}+\|f^+\|_{L^n(\Omega^+)}+\|f^-\|_{L^n(\Omega^-)}), \]
    where $C>0$ depends on $n$, $\lambda$, $\Lambda$, $\alpha$, and $[\psi]_{C^{1,\alpha}(B_1')}$.
\end{theo}

\begin{theo}
    Assume that $u\in C(B_1)$ satisfies
    \[\begin{cases}
        u\in\mathcal{S}^*(\lambda,\Lambda,f^\pm) & \text{in }\Omega^\pm, \\
        u_\nu^+-u_\nu^-=g & \text{on }\Gamma
    \end{cases}\]
    in the viscosity sense. Then $u\in C^{0,\gamma}(\overline{B_{1/2}})$ and
    \[ \|u\|_{C^{0,\gamma}(\overline{B_{1/2}})}\le C(\|u\|_{L^\infty(B_1)}+\|g\|_{L^\infty(\Gamma)}+\|f^+\|_{L^n(\Omega^+)}+\|f^-\|_{L^n(\Omega^-)}), \]
    where $\gamma\in(0,1)$ and $C>0$ depend on $n$, $\lambda$, $\Lambda$, $\alpha$, and $\|\psi\|_{C^{1,\alpha}(\overline{B_1'})}$.
\end{theo}

\begin{theo}[\cite{RB}] \label{theo:RB}
    Assume (A1), (A2), (A3'), (A4), and $F\in\mathbb{F}$. Let $u$ be a bounded viscosity solution to
    \begin{equation}\begin{cases}
        F(D^2u)=f^\pm & \text{in }\Omega^\pm, \\ u_\nu^+-u_\nu^-=g & \text{on }\Gamma.
    \end{cases}\end{equation}
    Then, $u^\pm\in C^{2,\alpha_0}(\overline{\Omega_{1/2}^\pm})$ for any $\alpha_0\in(0,\alpha)$.
\end{theo}
\section{Approximation as flat interface problems}
In this section, we aim to approximate \eqref{eq:TP} by flat interface problems. As a preparation, we prove the property that viscosity solutions to \eqref{eq:TP} with $C^2$ interfaces are stable under uniform limits. This result is a modification of \cite[Lemma 5.1]{SCS} to apply to our case.
\begin{prop}
    For $k\in\mathbb{N}$, let $u_k\in C(B_1)$ be viscosity solutions to
    \[\begin{cases}
        F_k^\pm(D^2u_k)=f_k^\pm & \text{in }\Omega_k^\pm, \\ (u_k^+)_\nu-(u_k^-)_\nu=g_k & \text{on }\Gamma_k,
    \end{cases}\]
    where $\Gamma_k=B_1\cap\{x_n=\psi_k(x')\}$, $\psi_k\in C^2(B_1')$, $\Omega_k^\pm=\{\pm(x_n-\psi_k(x'))>0\}$, $f_k^\pm\in C(\overline{\Omega_k^\pm})$ and $g_k\in C(\Gamma_k)$. We assume that there exist $u$, $f^\pm$, $g$ and $F^\pm\in\mathcal{E}(\lambda,\Lambda)$ such that the following hold.
    \begin{enumerate}
        \item[(i)] $F^\pm_k$ converge to $F^\pm$ on compact subsets of $\mathbb{S}^n$.
        \item[(ii)] $u_k$ converges to $u$ on compact subsets of $B_1$.
        \item[(iii)] $\|f_k^\pm-f^\pm\|_{L^\infty(\Omega_k^\pm)}\to0$ as $k\to\infty$.
        \item[(iv)] $\|\psi_k\|_{C^2(B_1')}\to0$ as $k\to\infty$, that is, $\Gamma_k\to\{x_n=0\}$ as $k\to\infty$.
        \item[(v)] $\|g_k-g\|_{L^\infty(\Gamma_k)}=\sup_{x'\in B_1'}|g_k(x',\psi_k(x'))-g(x',0)|\to0$ as $k\to\infty$.
    \end{enumerate} Then, $u$ is a viscosity solution to
    \[\begin{cases}
        F^\pm(D^2u)=f^\pm & \text{in }B_1^\pm, \\ u_\nu^+-u_\nu^-=g & \text{on }B_1\cap\{x_n=0\}.
    \end{cases}\]
\end{prop}
\begin{proof}
    We only prove that $u$ is a viscosity subsolution. By slight modifications, one can see that $u$ is a viscosity supersolution. \par
    Suppose that a $C^2$ function $\varphi$ touches $u$ at $x_0\in B_1^\pm$ from above, that is, $\varphi\ge u\text{ in }\overline{B_\delta(x_0)}$. We may assume $x_0\in B_1^+$ without loss of generality. Assumption (ii) implies that we can construct a sequence $\varepsilon_k$ such that $\varphi+\varepsilon_k\ge u_k \text{ in }\overline{B_\delta(x_0)}$. For $\delta_k\in(0,\delta)$ such that $\delta_k\to0$, we set
    \[ d_k=\inf_{B_{\delta_k}(x_0)}(\varphi+\varepsilon_k-u_k)\ge0. \]
    We fix $k$ large enough such that $\overline{B_{\delta_k}(x_0)}\subset\Omega_k^+$. Let $x_k\in\Omega_k^+$ be a point where the infimum is achieved, and set $c_k=\varepsilon_k-d_k$. Then, we note that $x_k\to x_0$ and $c_k\to0$ as $k\to\infty$. Moreover, $\varphi+c_k=\varphi+u_k(x_k)-\varphi(x_k)$ touches $u_k$ at $x_k$ from above. Since $u_k$ is a viscosity solution, we have
    \[ F^+_k(D^2\varphi(x_k))\ge f_k^+(x_k). \]
    Letting $k\to\infty$ leads to $F^+(D^2\varphi(x_0))\ge f^+(x_0)$. \par
    Suppose that a $C^2$ function $\varphi$ touches $u$ from above at $x_0\in B_1\cap\{x_n=0\}$ in a neighborhood of $x_0$. By a similar argument, we can construct a test function $\phi:=\varphi+c_k$ such that $\phi$ touches $u_k$ at $x_k$ from above. Then, either
    \[ F^\pm_k(D^2\phi(x_k))\ge f_k^\pm(x_k) \quad \text{or}\quad  \phi_\nu^+(x_k)-\phi_\nu^-(x_k)\ge g_k(x_k)\]
    holds. Passing to the limit, we get a conclusion.
\end{proof}
\begin{lem} \label{lem:app1}
    Let $F^\pm\in\mathbb{F}$ and let $u\in C(B_1)$ be a bounded viscosity solution to
    \[\begin{cases}
        F^\pm(D^2u)=f^\pm & \text{in }\Omega^\pm, \\ u_\nu^+-u_\nu^-=g & \text{on }\Gamma,
    \end{cases}\]
    and fix $a'\in\mathbb{R}^{n-1}$ and $b\in\mathbb{R}$. For any $\varepsilon>0$, there exists $\delta_0>0$ such that if
    \[ \max\left\{\begin{aligned} &\sup_{\substack{M\in\mathbb{S}^n \\ 
    M\neq0}}\frac{|F^+(M)-F^-(M)|}{\|M\|},\|\psi\|_{C^2(B_1')},\\
    &\|g-a'\cdot x'-b\|_{L^\infty(\Gamma)},\|f^\pm\|_{L^\infty(\Omega^\pm)}\end{aligned} \right\}\le\delta_0, \]
    then there exist $\mathcal{F}\in\mathbb{F}$ and $v\in C(B_1)$ satisfying
    \[\begin{cases}
        \mathcal{F}(D^2v)=0 & \text{in }B_{3/4}^\pm, \\
        v_{x_n}^+-v_{x_n}^-=a'\cdot x'+b & \text{on }B_{3/4}\cap\{x_n=0\},
    \end{cases}\]
    and
    \begin{equation} \label{eq:close}
    \max\left\{\sup_{\substack{M\in\mathbb{S}^n\\
    M\neq0}} \frac{|F^+(M)-\mathcal{F}(M)|}{\|M\|},\quad\sup_{\substack{M\in\mathbb{S}^n\\M\neq0}}\frac{|F^-(M)-\mathcal{F}(M)|}{\|M\|}\right\}\le \delta_0,
    \end{equation}
    such that
    \[ \|u-v\|_{L^\infty(B_{3/4})}\le\varepsilon. \]
\end{lem}
\begin{proof}
    We may assume $\|u\|_{L^\infty(B_1)}\le1$ without loss of generality. We proceed by contradiction.
    \begin{itembox}{Assumption}
        There exist $\varepsilon_0>0$ and sequences $(u_k,\:f_k,\:g_k,\:\Gamma_k,\:F_k^\pm)$ satisfying
        \begin{equation} \label{eq:cont}
        \max\left\{\begin{aligned} &\sup_{\substack{M\in\mathbb{S}^n\\
        M\neq0}}\frac{|F_k^+(M)-F_k^-(M)|}{\|M\|},\:\|\psi_k\|_{C^2(B_1')},\\ &\|g_k-a'\cdot x'-b\|_{L^\infty(\Gamma_k)},\:\|f_k^\pm\|_{L^\infty(\Omega^\pm_k)} \end{aligned}\right\}\leq\frac{1}{k},\end{equation}
        and
        \[\begin{cases}
            F_k^\pm(D^2u_k)=f^\pm_k & \text{in }\Omega_k^\pm, \\ (u_k^+)_\nu-(u_k^-)_\nu=g_k & \text{on }\Gamma_k,
        \end{cases}\]
        with $\|u_k\|_{L^\infty(B_1)}\le1$ such that for any $F\in\mathbb{F}$ satisfying
        \[\max\left\{\sup_{\substack{M\in\mathbb{S}^n\\
        M\neq0}} \frac{|F_k^+(M)-F(M)|}{\|M\|},\quad\sup_{\substack{M\in\mathbb{S}^n\\
        M\neq0}}\frac{|F_k^-(M)-F(M)|}{\|M\|}\right\}\le \frac{1}{k},\]
        and for any $v\in C(B_1)$ satisfying
        \[\begin{cases}
            F(D^2v)=0 & \text{in }B_{3/4}^\pm, \\ v_{x_n}^+-v_{x_n}^-=a'\cdot x'+b & \text{on }B_{3/4}\cap\{x_n=0\},
        \end{cases}\]
        we have $ \|u_k-v\|_{L^\infty(B_{3/4})}>\varepsilon_0 $.
    \end{itembox}
    Since $F_k^\pm\in \mathbb{F}\subset\mathcal{E}(\lambda,\Lambda)$, we have $\|u_k\|_{C^{0,\gamma}(\overline{B_{3/4}})}\le C(n,\lambda,\Lambda,\gamma)$ for some $\gamma\in(0,1)$ by using interior $C^{0,\gamma}$ estimates in \cite{SCS}. This leads us to see that $\{u_k\}$ is uniformly bounded and equicontinuous on $B_{3/4}$. Thus there exist a subsequence $u_{k_j}$ and a limit $u_\infty$ such that $u_{k_j}$ converges to $ u_\infty$ uniformly on compact subsets of $B_{3/4}$ by the Arzela's theorem. \par
    On the other hand, $F_k^\pm$ are also uniformly bounded and equicontinuous on compact subsets of $\mathbb{S}^n$, and thus $F_k^\pm$ converge to $F_\infty$. Note that $F_k^+$ and $F^-_k$ converge to the same operator $F_\infty$ due to \eqref{eq:cont}. By the stability result, we see that $u_\infty$ is a viscosity solution to
    \[\begin{cases}
        F_\infty(D^2u_\infty)=0 & \text{in }B_{3/4}^\pm, \\ (u_\infty^+)_{x_n}-(u_\infty^-)_{x_n}=a'\cdot x'+b & \text{on }B_{3/4}\cap\{x_n=0\}.
    \end{cases}\]
    Choosing $v=u_\infty$ and $F=F_\infty$ leads to a contradiction. Indeed, for sufficiently large $k\in\mathbb{N}$, we have\[ \|u_k-v\|_{L^\infty(B_{3/4})}\le\frac{\varepsilon_0}{2}<\varepsilon_0. \]
\end{proof}
A similar statement holds for the function obtained by subtracting a quadratic polynomial from $u$. Although the following lemma is technical, it plays an important role in the proof of the main theorem.
\begin{lem} \label{lem:app2}
    Let $u\in C(B_1)$ satisfy
    \[\begin{cases}
        F^\pm(D^2u)=f^\pm & \text{in }\Omega^\pm, \\ u_\nu^+-u_\nu^-=g & \text{on }\Gamma,
    \end{cases}\] in the viscosity sense and $\|u\|_{L^\infty(B_1)}\le1$. We set
    \[ \Phi^\pm(x)=u^\pm(x)-P^\pm(x), \]
    where $P^\pm(x)=\frac{1}{2}x^tA^\pm x+b^\pm\cdot x+c$ are quadratic polynomials defined in $B_1^\pm$ and satisfy $F^\pm(D^2P^\pm)=0$ in $B_1^\pm$, and the coefficients of $P^\pm$ satisfy
    \[\begin{cases}
        b_i^+-b_i^-=0 & i<n ,\\ b_n^+-b_n^-=g(0) &i=n,\end{cases}\quad  \begin{cases}
        A_{ij}^+-A_{ij}^-=0 & i,j<n, \\ A_{nj}^+-A_{nj}^-=\del{g}{x_j}(0) & j<n,
    \end{cases}\]
    and $\|A^\pm\|+|b^\pm|+|c|\leq C_0$, where $C_0>0$ is a universal constant. Moreover, we set $h=\Phi^+-\Phi^-=P^+-P^-$ on $\Gamma$.
    Then, for any $\varepsilon>0$, there exists $\bar{\delta}>0$ depending on $n$, $\lambda$, $\Lambda$, $\alpha$, $\|g\|_{C^1(\Gamma)}$ and $C_0$ such that if
    \[\max\left\{\begin{aligned}
    &\sup_{\substack{M\in\mathbb{S}^n\\
    M\neq0}}\frac{|F^+(M)-F^-(M)|}{\|M\|},\|h\|_{C^2(\Gamma)},\|\psi\|_{C^2(B_1')},\\
    &\|g-\nabla'g(0)\cdot x'-g(0)\|_{L^\infty(\Gamma)},\|f^\pm\|_{L^\infty(\Omega^\pm)}\end{aligned}\right\}\leq\bar{\delta},\]
    then
    \[\|\Phi-v\|_{L^\infty(B_{1/2})}\le\varepsilon,\]
    where $v$ is given in Lemma \ref{lem:app1} with $a'$ and $b$ replaced by $\nabla'g(0)$ and $g(0)$ respectively.
\end{lem}
\begin{proof}
    By multiplying by a suitable cut-off function $\eta\in C_0^\infty(\Gamma)$ such that $\eta\equiv1\text{ on }\Gamma_{3/4}$, we can obtain $H=h\eta\in C_0^2(\Gamma_{7/8})$. Fix $\varepsilon>0$ and let $\delta_0>0$ be the constant given in Lemma \ref{lem:app1}. Let $w^\pm\in C(\overline{\Omega_{7/8}^\pm})$ be solutions to
    \[\begin{cases}
        F^+(D^2w^+)=0 & \text{in }\Omega_{7/8}^+, \\
        w^+=\Phi^+-\frac{1}{2}H & \text{on }\Gamma_{7/8}, \\
    w^+ = \Phi^+ & \text{on } \partial\Omega_{7/8}^+\setminus\Gamma_{7/8},
    \end{cases}\quad\text{and}\quad \begin{cases}
        F^-(D^2w^-)=0 & \text{in }\Omega_{7/8}^-, \\
    w^-=\Phi^-+\frac{1}{2}H & \text{on }\Gamma_{7/8}, \\
    w^-=\Phi^- & \text{on }\partial\Omega_{7/8}^-\setminus\Gamma_{7/8},
    \end{cases}\]
    respectively. Since the boundary data on $\Omega_{7/8}^\pm$ is continuous, $w^\pm$ exist. In particular, we note that $w=w^+\chi_{\overline{\Omega_{3/4}^+}}+w^-\chi_{\overline{\Omega_{3/4}^-}}\in C(\overline{B_{3/4}})$. We aim to prove that $w$ satisfies the assumptions of Lemma \ref{lem:app1} in $B_{3/4}$. It is clear that $w$ is bounded in $\overline{B_{3/4}}$. In addition, we have
    \[\begin{cases}
        \Phi^\pm-w^\pm\in\mathcal{S}\left(\frac{\lambda}{n},\Lambda,f^\pm \right) & \text{in }\Omega_{7/8}^\pm, \\
        \Phi^\pm-w^\pm=\pm\frac{1}{2}H & \text{on }\Gamma_{7/8}, \\
        \Phi^\pm-w^\pm=0 & \text{on }\partial\Omega_{7/8}^\pm\setminus\Gamma_{7/8}.
    \end{cases}\]
    The ABP estimate implies
    \begin{align*}
        \|\Phi^\pm-w^\pm\|_{L^\infty(\Omega_{7/8}^\pm)}&\le \|\Phi^\pm-w^\pm\|_{L^\infty(\partial\Omega_{7/8}^\pm)}+C(n,\lambda,\Lambda)\|f^\pm\|_{L^n(\Omega_{7/8}^\pm)} \\
        &\le \frac{1}{2}\|H\|_{L^\infty(\Gamma_{7/8})}+C(n,\lambda,\Lambda)\|f^\pm\|_{L^n(\Omega_{7/8}^\pm)}\le C_1\bar{\delta}.
    \end{align*}On the other hand, since $h\in C^2(\Gamma)$ and $f^\pm\in C^{0,\alpha}(\overline{\Omega^\pm})$, the boundary pointwise estimate \cite{LZ} implies that for $x_0\in \Gamma_{3/4}$
    \[ |\nabla(\Phi^\pm-w^\pm)(x_0)|\le C(\|\Phi^\pm-w^\pm\|_{L^\infty(\Omega_{3/4}^\pm)}+\|h\|_{C^{1,\alpha}(x_0)}+\|f^\pm\|_{C^{-1,\alpha}(x_0)})\le C_2\bar{\delta}. \]
    Here we derive the transmission condition that $w$ must satisfy. Let $\varphi$ be a test function touching $w$ from above at $x_0$. Then $\phi=\varphi+u-w$ is a test function touching $u$ from above since $u$ and $w$ have the $C^1$ regularity. By the definition of viscosity subsolutions, we have $\phi_{\nu}^+(x_0)-\phi_\nu^-(x_0)\ge g(x_0)$. Therefore we obtain
    \begin{align*}
        \varphi_\nu^+(x_0)-\varphi_\nu^-(x_0)&\ge g(x_0)-(\Phi^+-w^+)_\nu(x_0)+(\Phi^--w^-)_\nu(x_0) \\
        &\hspace{2cm}-(P^+-P^-)_\nu(x_0) \\
        &\equiv G(x_0).
    \end{align*}
    Combining this with the result of a similar argument, we see that $w_\nu^+-w_\nu^-=G$ on $\Gamma_{3/4}$ in the viscosity sense. Here, we estimate $(P^+-P^-)_\nu(x_0)$. Since
    \begin{gather*}
    \nabla (P^+-P^-)(x)=(\nabla' g(0)x_n,\nabla' g(0) \cdot x'+(A_{nn}^+-A_{nn}^-) x_n + g(0)), \\
    \nu(x')=\frac{(-\nabla'\psi(x'),1)}{\sqrt{1+|\nabla'\psi(x')|^2}}=:(\nu'(x'),\nu_n(x')),
    \end{gather*}
    we obtain
    \[ \begin{aligned} (P^+ - P^-)_\nu(x_0) &=( \psi(x_0') \nabla' g(0)) \cdot \left( -\nu_n(x_0') \nabla' \psi(x_0') \right) \\
    &\hspace{1.5cm}+(\nabla' g(0)\cdot x_0'+g(0)+(A_{nn}^+ - A_{nn}^-)\psi(x_0')) \nu_n(x_0') \\
    &= \nu_n(x_0') \Big( \nabla' g(0) \cdot x_0' + g(0) + (A_{nn}^+ - A_{nn}^-) \psi(x_0')\\
    &\hspace{2cm} -\psi(x_0') \nabla' g(0) \cdot \nabla' \psi(x_0') \Big), \end{aligned} \]
    and
    \begin{align*}
        (P^+-P^-)_\nu(x_0)&= \nabla'g(0)\cdot x_0'+g(0)-(1-\nu_n(x_0'))\Big( \nabla' g(0) \cdot x_0' + g(0)\Big) \\
        &\hspace{5mm}+\nu_n(x_0')\Big( (A_{nn}^+ - A_{nn}^-) \psi(x_0')-\psi(x_0') \nabla' g(0) \cdot \nabla' \psi(x_0') \Big).
    \end{align*}
    Then, since it follows from $(1+t)^{-\frac{1}{2}}\ge1-\frac{1}{2}t$ for $t\ge0$ that
    \begin{align*}
        |1-\nu_n(x')|&=\left| 1-\frac{1}{\sqrt{1+|\nabla'\psi(x')|^2}} \right| \\
        &\le\frac{1}{2}|\nabla'\psi(x')|^2\le\frac{1}{2}\|\nabla'\psi\|_{L^\infty(B_1')}^2,
    \end{align*}
    we have
    \begin{align*}
        &\|(P^+-P^-)_\nu-\nabla'g(0)\cdot x'-g(0)\|_{L^\infty(\Gamma_{3/4})} \\
        &\hspace{2cm}\le \|(1-\nu_n)(\nabla'g(0)\cdot x'+g(0))\|_{L^\infty(\Gamma_{3/4})} \\
        &\hspace{3cm}+\|\psi\|_{L^\infty(B_{3/4}')}\|(A_{nn}^+-A_{nn}^-)-\nabla'g(0)\cdot \nabla'\psi(x'_0)\|_{L^\infty(\Gamma_{3/4})} \\
        &\hspace{2cm}\le \frac{1}{2}(\bar{\delta})^2\|g\|_{C^1(\Gamma)}+\bar{\delta}(2C_0+\|g\|_{C^1(\Gamma)}\bar{\delta})\le C_3\bar{\delta},
    \end{align*}
    where we used the fact that $\bar{\delta}>0$ is small enough. The triangle inequality implies
    \begin{align*}
        &\|G\|_{L^\infty(\Gamma_{3/4})}\le \|g-\nabla'g(0)\cdot x'-g(0)\|_{L^\infty(\Gamma_{3/4})} \\
        &\hspace{3cm}+\|\nabla(\Phi^+-w^+)\|_{L^\infty(\Gamma_{3/4})}+\|\nabla(\Phi^--w^-)\|_{L^\infty(\Gamma_{3/4})} \\
        &\hspace{3cm}+\|(P^+-P^-)_\nu-\nabla'g(0)\cdot x'-g(0)\|_{L^\infty(\Gamma_{3/4})} \\
        &\hspace{2cm}\le \bar{\delta}+2C_2\bar{\delta}+C_3\bar{\delta}=C_4\bar{\delta}.
    \end{align*}
    If $\bar{\delta}\le\frac{\delta_0}{C_4}$, we apply Lemma \ref{lem:app1} to $w$ in $B_{3/4}$ with $a'=0$ and $b=0$, and we obtain $\|w-v\|_{L^\infty(B_{1/2})}\le\frac{\varepsilon}{2}$. Choosing $\bar{\delta}$ such that $\bar{\delta}\le\min\{\frac{\varepsilon}{2C_1},\frac{\delta_0}{C_4}\}$, we have
    \[ \|\Phi-v\|_{L^\infty(B_{1/2})}\le \|\Phi-w\|_{L^\infty(B_{1/2})}+\|w-v\|_{L^\infty(B_{1/2})}\le\varepsilon. \]
\end{proof}
\begin{lem} \label{lem:osc}
    We assume the same conditions as those in Lemma \ref{lem:app1}. Then, there exist $C_0>0$, $\rho_0>0$, and $\delta_1=\delta_1(\rho_0)>0$ such that if
    \[\max\left\{ \begin{aligned}
    &\sup_{\substack{M\in\mathbb{S}^n \\
    M\neq0}}\frac{|F^+(M)-F^-(M)|}{\|M\|},\|\psi\|_{C^2(B_1')},\\
    &\|g-\nabla'g(0)\cdot x'-g(0)\|_{L^\infty(\Gamma)},\|f^\pm\|_{L^\infty(\Omega^\pm)} \end{aligned}\right\}\le\delta_1,\]
    then there exist quadratic polynomials
    \[ P^\pm(x)=\frac{1}{2}x^tA^\pm x+b^\pm\cdot x+c, \]
    satisfying
    \begin{gather*}\begin{cases}
        b_i^+-b_i^-=0 & i<n ,\\ b_n^+-b_n^-=g(0) &i=n,\end{cases}\quad  \begin{cases}
        A_{ij}^+-A_{ij}^-=0 & i,j<n, \\ A_{nj}^+-A_{nj}^-=\del{g}{x_j}(0) & j<n,
    \end{cases} \\ \|A^\pm\|+|b^\pm|+|c|\leq C_0,\end{gather*}
    and $F^\pm(A^\pm)=0$ such that
    \[ \|u^\pm-P^\pm\|_{L^\infty(\Omega_\rho^\pm)} \le\rho^{2+\beta}, \]
    for some $\beta\in(0,\alpha_0)$ and $\rho\in(0,\rho_0)$, where $\alpha_0\in(0,\alpha)$ is given in Theorem \ref{theo:RB}.
\end{lem}
\begin{proof}
    Let $0<\varepsilon<\frac{1}{2}$, $0<\rho\le\frac{1}{2}$ be constants to be determined. By Lemma \ref{lem:app1}, there exist an operator $\mathcal{F}$ and a function $v$ satisfying
    \[\begin{cases}
        \mathcal{F}(D^2v)=0 & \text{in }B_{1/2}^\pm, \\ v_{x_n}^+-v_{x_n}^-=\nabla'g(0)\cdot x'+g(0) & \text{on }B_{1/2}\cap\{x_n=0\},
    \end{cases}\]
    such that $\|u-v\|_{L^\infty(B_{1/2})}\le\varepsilon$. Noting that $\mathcal{F}$ is a quasiconcave operator, we know $v^\pm\in C^{2,\alpha_0}(\overline{B_{1/3}^\pm})$ by Theorem \ref{theo:RB}. Hence there exists a polynomial
    \[ P_v^\pm(x)=\frac{1}{2}x^tD^2v^\pm(0)x+\nabla v^\pm(0)\cdot x+v(0), \]
    which satisfies $\|D^2v^\pm(0)\|+|\nabla v(0)|+|v(0)|\le C_0$ such that
    \[ \|v^\pm-P_v^\pm\|_{L^\infty(B_\rho^\pm)}\le C_0\rho^{2+\alpha_0}, \]
    for some $\rho$ small enough. It is clear that $\mathcal{F}(D^2P_v^\pm)=0$. Note that $C_0$ is independent of $\varepsilon$ and the choice of $v$. \par
    We write $A^\pm=D^2v^\pm(0)$. By the assumption, we have
    \[ |F^\pm(A^\pm)|=|F^\pm(A^\pm)-\mathcal{F}(A^\pm)|\le \delta_1\|A^\pm\|\le C_0\delta_1. \]
    Since $F^\pm(A^\pm+te_n\otimes e_n)$ is strictly increasing with respect to $t\in\mathbb{R}$, there exist $t_*^\pm$ such that
    \[ F^\pm(A^\pm+t_*^\pm e_n\otimes e_n)=0. \]
    The fact that $F^\pm\in\mathcal{E}(\lambda,\Lambda)$ implies
    \[ |t_*^\pm|\le\frac{1}{\lambda}|F^\pm(A^\pm)|\le\frac{C_0}{\lambda}\delta_1. \]
    Then, we define
    \[ P^\pm=\frac{1}{2}x^t(A^\pm+t_*^\pm e_n\otimes e_n)x+\nabla v^\pm(0)\cdot x+v(0), \]
    which satisfies $F^\pm(D^2P^\pm)=0$ and $\|P^\pm-P_v^\pm\|_{L^\infty(\Omega_\rho^\pm)}\le\frac{C_0}{\lambda}\delta_1\rho^2$. \par
    We choose $\beta\in(0,\alpha_0)$, $\rho_0>0$ such that $C_0\rho_0^{2+\alpha_0}\le\frac{1}{3}\rho_0^{2+\beta}$, and $\varepsilon=\frac{1}{3}\rho^{2+\beta}_0$. Moreover, we fix $\delta_1=\min\{\frac{\lambda}{3C_0}\rho_0^\beta,\bar{\delta}\}$, where $\bar{\delta}$ is the constant obtained by substituting $\varepsilon=\frac{1}{3}\rho_0^{2+\beta}$ into Lemma \ref{lem:app2}. The triangle inequality implies
    \begin{align*}
        &\|u^\pm-P^\pm\|_{L^\infty(\Omega_\rho^\pm)} \\
        &\hspace{2cm}\le \|u^\pm-v^\pm\|_{L^\infty(\Omega_\rho^\pm)}+\|v^\pm-P_v^\pm\|_{L^\infty(\Omega_\rho^\pm)}+\|P_v^\pm-P^\pm\|_{L^\infty(\Omega_\rho^\pm)} \\
        &\hspace{2cm}\le \varepsilon+C_0\rho^{2+\alpha_0}+\frac{C_0}{\lambda}\delta_1\rho^2 \\
        &\hspace{2cm}\le \frac{1}{3}\rho^{2+\beta}+\frac{1}{3}\rho^{2+\beta}+\frac{1}{3}\rho^{2+\beta}=\rho^{2+\beta},
    \end{align*}
    which is the desired estimate.
\end{proof}

\section{\texorpdfstring{\(C^{2,\beta}\)} regularity up to the interface}
In this section, we prove Theorem \ref{theo:main}. Before proving it, we notice that we can make the data small enough. This method is also used in \cite{SCS} and \cite{RB}. For a viscosity solution $u$ to \eqref{eq:TP}, we define\[ v(x)=\frac{u(rx)}{\sigma} \] where $r$ and $\sigma$ are to be determined. Then, $v$ solves
\begin{equation}\begin{cases}
        F^\pm_{r,\sigma}(D^2v)=f^\pm_{r,\sigma} & \text{in }\Omega^\pm_{r}:=\{x\in B_1\mid rx\in\Omega^\pm\} \\
        v_\nu^+-v_\nu^-=g_{r,\sigma} & \text{on }\Gamma_{r}:=\{x\in\Gamma\mid rx\in\Gamma\},
    \end{cases}
\end{equation}
where $ F^\pm_{r,\sigma}(M)=\frac{r^2}{\sigma}F^\pm(\frac{\sigma}{r^2}M)$, $f^\pm_{r,\sigma}(x)=\frac{r^2}{\sigma}f^\pm(rx)$, $g_{r,\sigma}(x)=\frac{r}{\sigma}g(rx)$, and $\psi_r(x')=\frac{1}{r}\psi(rx')$. We can easily see $F^\pm_{r,\sigma}\in\mathbb{F}$ and
\[ \sup_{\substack{M\in\mathbb{S}^n \\ 
M\neq0}}\frac{|F^+_{r,\sigma}(M)-F^-_{r,\sigma}(M)|}{\|M\|}=\sup_{\substack{M\in\mathbb{S}^n \\
M\neq0}}\frac{|F^+(\frac{\sigma}{r^2}M)-F^-(\frac{\sigma}{r^2}M)|}{\frac{\sigma}{r^2}\|M\|}\le\delta_1. \]
By direct calculation, we can estimate $\|D^2\psi_r(0)\|=r\|D^2\psi(0)\|$,
\begin{align*}
    [\psi_r]_{C^{2,\alpha}(0)}&=\sup_{x'\in B_1',x'\neq0}\frac{\|D^2_{x'}\psi_r(x')-D^2_{x'}\psi_r(0)\|}{|x'|^\alpha} \\
    &=r^{1+\alpha}\sup_{x'\in B_1',x'\neq0}\frac{\|D^2_{x'}\psi(rx')-D^2_{x'}\psi(0)\|}{|rx'|^\alpha}\le r^{1+\alpha}[\psi]_{C^{2,\alpha}(0)},\\
    [g_r]_{C^{1,\alpha}(0)}&= \sup_{x\in \Gamma,x\neq0}\frac{|\nabla'g_{r,\sigma}(x)-\nabla' g_{r,\sigma}(0)|}{|x|^\alpha} \\
    &=\frac{r^{2+\alpha}}{\sigma}\sup_{x\in \Gamma,x\neq0}\frac{|\nabla'g(rx)-\nabla'g(0)|}{|rx|^\alpha}\le \frac{r^{2+\alpha}}{\sigma}[g]_{C^{1,\alpha}(0)},
\end{align*}
and
\begin{align*}
    [f_{r,\sigma}^\pm]_{C^{0,\alpha}(0)}&=\sup_{x\in \Omega_r^\pm,x\neq0}\frac{|f_{r,\sigma}^\pm(x)-f_{r,\sigma}^\pm(0)|}{|x|^\alpha} \\
    &=\frac{r^{2+\alpha}}{\sigma}\sup_{x\in\Omega^\pm,x\neq0}\frac{|f^\pm(rx)-f^\pm(0)|}{r^\alpha|x|^\alpha}\le\frac{r^{2+\alpha}}{\sigma}[f^\pm]_{C^{0,\alpha}(0)}.
\end{align*}
Therefore, by choosing
\begin{equation} \begin{split}
    r&=\min\left\{ \frac{\tilde{\delta}}{\|D^2_{x'}\psi(0)\|},\left( \frac{\tilde{\delta}}{[\psi]_{C^{2,\alpha}(0)}}\right)^\frac{1}{1+\alpha} \right\},\\
    \sigma&=\|u\|_{L^\infty(B_1)}+\frac{r^{2+\alpha}}{\tilde{\delta}}([g]_{C^{1,\alpha}(0)}+[f^\pm]_{C^{0,\alpha}(0)})+\|g\|_{C^1(\Gamma)},
\end{split}\end{equation}
and a proper rotation, we may assume that
\begin{itemize}
    \item $\|u\|_{L^\infty(B_1)}\le1$,
    \item $\psi(0)=0,\:\nabla'\psi(0)=0,\:\|D^2_{x'}\psi(0)\|\le\tilde{\delta},\:[\psi]_{C^{2,\alpha}(0)}\le\tilde{\delta}$,
    \item $[g]_{C^{1,\alpha}(0)}\le\tilde{\delta}$, $\|g\|_{C^1(\Gamma)}\le1$, $[f^\pm]_{C^{0,\alpha}(0)}\le\tilde{\delta}$,
\end{itemize}
without loss of generality, where $\tilde{\delta}$ is a universal constant that is fixed in the proof. If $[\psi]_{C^{2,\alpha}(0)}=0$ and $\|D^2_{x'}\psi(0)\|=0$, then we assume $r=1$. \par
We now proceed to the proof of the main theorem. We assume that the change of variables above has been applied to all functions appearing in the proof.
\begin{proof}[Proof of Theorem \ref{theo:main}]
    We show the following claim by induction.
\begin{claim}
    For $k\ge1$, there exist quadratic polynomials
    \[ P_k^\pm(x)=\frac{1}{2}x^tA_k^\pm x+b_k^\pm\cdot x+c_k \] satisfying $F^\pm(A_k^\pm)=0$ and
    \begin{align}
    &\begin{cases}
        (b_k^+)_i-(b_k^-)_i=0 & i<n, \\
        (b_k^+)_n-(b_k^-)_n=g(0) &i=n,\end{cases}\\
    &\begin{cases}
        (A_k^+)_{ij}-(A_k^-)_{ij}=0 & i,j<n, \\
        (A_k^+)_{nj}-(A_k^-)_{nj}=\del{g}{x_j}(0) & j<n,
    \end{cases} \\
    \label{eq:induction} 
    &\rho^{2(k-1)}\|A_k^\pm-A_{k-1}^\pm\|+\rho^{k-1}|b^\pm_k-b_{k-1}^\pm|+|c_k-c_{k-1}|\leq C_0\rho^{(k-1)(2+\beta)},
    \end{align}
    with $P_0^\pm=0$ such that
    \begin{equation}
        \|u^\pm-P_k^\pm\|_{L^\infty(\Omega^\pm_{\rho^k})}\le\rho^{k(2+\beta)}.
    \end{equation}
\end{claim}
    When $k=1$, using Taylor expansion and the mean value theorem, we have
    \begin{align*}
        |\psi(x')|&=\left| \psi(0)+\nabla'\psi(0)\cdot x'+\frac{1}{2}(x')^tD^2_{x'}\psi(\theta x')x' \right|\\
        &\le\frac{1}{2}\|D^2_{x'}\psi\|_{L^\infty(B_1')}, \\
        |\nabla'\psi(x')|&=|\nabla'\psi(x')-\nabla'\psi(0)|\\ &\le\|D^2_{x'}\psi\|_{L^\infty(B_1')}, \\ 
        \|D^2_{x'}\psi\|_{L^\infty(B_1')}&\le \sup\|D^2_{x'}\psi(x')-D^2_{x'}\psi(0)\|+\|D^2_{x'}\psi(0)\|\\
        &\le[\psi]_{C^{2,\alpha}(0)}+\|D^2_{x'}\psi(0)\|\le2\tilde{\delta},
    \end{align*}
    where $\theta\in[0,1]$, and thus $\|\psi\|_{C^2(B_1')}\le 5\tilde{\delta}$. In addition, it is clear that $\|g-\nabla'g(0)\cdot x'-g(0)\|_{L^\infty(\Gamma)}\le[g]_{C^{1,\alpha}(0)}\le\tilde{\delta}$ and $\|f^\pm\|_{L^\infty(\Omega^\pm)}\le[f^\pm]_{C^{0,\alpha}(0)}\le\tilde{\delta}$.
    Hence, we immediately see that there exist $P_1^\pm$, and it makes Claim true. \par
    When $k\ge2$, we set $w:\overline{B_1}\to\mathbb{R}$ as
    \[ w(x)=\frac{u(\rho^kx)-P_k(\rho^kx)}{\rho^{k(2+\beta)}}, \]
    where $P_k(x)=P_k^+\chi_{\Omega^+_k}+P_k^-\chi_{\Omega_k^-}$ and $\Omega_k^\pm=\{x\in B_1\mid \rho^kx\in\Omega^\pm\}$. Then, $\|w\|_{L^\infty(B_1)}\le1$ and $w$ solves
    \begin{equation}\begin{cases}
        F_k^\pm(D^2w)=f_k^\pm & \text{in }\Omega_k^\pm, \\
        w_\nu^+-w_\nu^-=g_k & \text{on }\Gamma_k,
    \end{cases}\end{equation}
    where
    \begin{align*}
        F_k^\pm(M)&= \rho^{-k\beta}F^\pm(\rho^{k\beta}M+A_k^\pm), \\ f_k^\pm(x)&=\rho^{-k\beta}f^\pm(\rho^kx), \\
        g_k(x)&=\rho^{-k(1+\beta)}(g(\rho^kx)-(A_k^+-A_k^-)(\rho^kx)\cdot \nu(\rho^kx)-(b_k^+-b_k^-)\cdot\nu(\rho^kx)), \\
        \Gamma_k&=\{x\in B_1\mid x_n=\psi_k(x):=\rho^{-k}\psi(\rho^kx)\}.
    \end{align*}
    If we verify that $w$ satisfies the assumptions of Lemma \ref{lem:app2} and Lemma \ref{lem:osc}, then it follows that Claim is true. In fact, we easily see $F_k^\pm\in\mathbb{F}$, $F_k^\pm(0)=0$, and
    \[\|f_k^\pm\|_{L^\infty(\Omega_k^\pm)}=\rho^{-k\beta}\|f^\pm(\rho^k\cdot)-f^\pm(0)\|_{L^\infty(\Omega_k^\pm)}\le\rho^{k(\alpha-\beta)}[f^\pm]_{C^{0,\alpha}(0)}\le\tilde{\delta}.\]
    Moreover, since
    \begin{align*}
        |\psi_k(x')|&=\left|\psi_k(0)+\nabla'\psi_k(0)\cdot x'+\frac{1}{2}x'D^2_{x'}\psi_k(\theta x')x'\right|\\
        &\le\frac{1}{2}\|D^2_{x'}\psi_k\|_{L^\infty(B_1')}, \\
        |\nabla'\psi_k(x')|&=|\nabla'\psi_k(x')-\nabla'\psi_k(0)|\\
        &\le\|D^2_{x'}\psi_k\|_{L^\infty(B_1')}, \\
        \|D^2_{x'}\psi_k\|_{L^\infty(B_1')}&\le \rho^k(\sup\|D^2_{x'}\psi(\rho^kx')-D^2_{x'}\psi(0)\|+\|D^2_{x'}\psi(0)\|)\\
        &\le\rho^k(\rho^{k\alpha}+1)\tilde{\delta}\le2\tilde{\delta},
    \end{align*}
    we obtain $\|\psi_k\|_{C^2(B_1)}\le5\tilde{\delta}$. We proceed to estimate $\|g_k-\nabla'g_k(0)\cdot x'-g(0)\|_{L^\infty(\Gamma_k)}$. Since $\nabla'g_k(0)=0$ and $g(0)=0$, it is enough to show $|g_k(x)|\le\delta_1$. We can compute
    \begin{equation} \label{eq:gk} \begin{split}
        |g_k(x)|&= \rho^{-k(1+\beta)}|g(\rho^kx)-\nabla'g(0)\cdot(\rho^kx')\nu_n(\rho^kx') \\
        &\hspace{1.5cm}-(A_k^+-A_k^-)_{nn}\rho^kx_n\nu_n(\rho^kx')-g(0)\nu_n(\rho^kx')| \\
        &\le\rho^{-k(1+\beta)}|g(\rho^kx)-g(0)-\nabla'g(0)\cdot(\rho^kx')| \\
        &\hspace{1.5cm}+\rho^{-k(1+\beta)}|g(0)+\nabla'g(0)\cdot(\rho^kx')||\{1-\nu_n(\rho^kx')\}| \\
        &\hspace{1.5cm}+\rho^{-k(1+\beta)}|(A_k^+-A_k^-)_{nn}\psi(\rho^kx')\nu(\rho^kx')|.
    \end{split}\end{equation}
    Using $\psi(0)=0$, and $\nabla'\psi(0)=0$, we can estimate
    \begin{align*}
        (\text{1st term})&\le \rho^{-k(1+\beta)}[g]_{C^{1,\alpha}(0)}|\rho^kx'|^{1+\alpha} \le\rho^{k(\alpha-\beta)}[g]_{C^{1,\alpha}(0)}\le[g]_{C^{1,\alpha}(0)}, \\
        (\text{3rd term})&\le\rho^{-k(1+\beta)}|(A_k^+-A_k^-)_{nn}| \\
        &\hspace{2cm}\times\left|\frac{1}{2}(\rho^kx')^tD^2_{x'}\psi(0)(\rho^kx')+[\psi]_{C^{2,\alpha}(0)}(\rho^kx')^{2+\alpha}\right| \\
        &\le\frac{1}{2}|(A_k^+-A_k^-)_{nn}|(\|D^2_{x'}\psi(0)\|+[\psi]_{C^{2,\alpha}(0)}).
    \end{align*}
    Using the fact that
    \[ \nu(y')=\frac{(-\nabla'\psi(y'),1)}{\sqrt{1+|\nabla'\psi(y')|^2}}, \]
    and $(1+t)^{-\frac{1}{2}}\ge1-\frac{1}{2}t$ for $t\ge0$, we obtain
    \begin{align*}
        |1-\nu_n(\rho^kx')|&=\left| 1-\frac{1}{\sqrt{1+|\nabla'\psi(\rho^kx')|^2}} \right| \\
        &\le\frac{1}{2}|\nabla'\psi(\rho^kx')|^2\\
        &\le\frac{1}{2}\|D^2_{x'}\psi\|_{L^\infty(B_1')}^2|\rho^kx'|^2 \\
        &\le 2\rho^{2k}(\tilde{\delta})^2.
    \end{align*}
    Moreover,
    \begin{align*}
        |(A_k^+-A_k^-)_{nn}|&\le \|A_k^+\|+\|A_k^-\| \\
        &\le \sum_{j=1}^k\|A_j^+-A_{j-1}^+\|+\sum_{j=1}^k\|A_j^+-A_{j-1}^-\| \\
        &\le \frac{C_0\rho^{-\beta}}{1-\rho^\beta}+\frac{C_0\rho^{-\beta}}{1-\rho^\beta}\le C_1.
    \end{align*}
    Combining these estimates, we have
    \[ |g_k(x)|\le [g]_{C^{1,\alpha}(0)}+2\|g\|_{C^1(\Gamma)}(\tilde{\delta})^2+C_1(\|D^2_{x'}\psi(0)\|+[\psi]_{C^{2,\alpha}(0)})\le C_2\tilde{\delta}. \]
    The rest is the smallness of $h=w^+-w^-$. Since $u\in C(B_1)$, we have for $x\in\Gamma_k$
    \begin{align*}
        h(x')&= \frac{1}{\rho^{k(2+\beta)}}\Big(\frac{1}{2}(A_k^+-A_k^-)_{nn}(\rho^kx)_n)^2 \\
        &\hspace{2cm}+\nabla'g(0)\cdot(\rho^kx')(\rho^kx_n)+g(0)(\rho^kx_n) \Big) \\
        &= \frac{(A_k^+-A_k^-)_{nn}}{2\rho^{k(2+\beta)}}\psi(\rho^kx')^2+\frac{\nabla'g(0)\cdot x'}{\rho^{k(1+\beta)}}\psi(\rho^kx')+\frac{g(0)}{\rho^{k(2+\beta)}}\psi(\rho^kx'),
    \end{align*}
    by a direct calculation, and thus $h\in C^2(\Gamma_k)$.
    By differentiating $h(x')$, we obtain
    \begin{align*}
        \nabla'h(x')&=\frac{(A_k^+-A_k^-)_{nn}}{\rho^{k(1+\beta)}}\psi(\rho^kx')\nabla'\psi(\rho^kx')+\frac{1}{\rho^{k(1+\beta)}}\Big(\nabla'g(0)\psi(\rho^kx')\\
        &\hspace{1cm} +\rho^k(\nabla'g(0)\cdot x')\nabla'\psi(\rho^kx')\Big)+\frac{g(0)}{\rho^{k(1+\beta)}}\nabla'\psi(\rho^kx'), \\
        D^2_{x'}h(x')&=\frac{(A_k^+-A_k^-)_{nn}}{\rho^{k\beta}}\left(\nabla'\psi(\rho^kx)\otimes\nabla'\psi(\rho^kx)+\psi(\rho^kx)D^2_{x'}\psi(\rho^kx)\right) \\
        &\hspace{1cm}+\frac{\nabla'g(0)\otimes\nabla'\psi(\rho^kx)}{\rho^{k\beta}} \\
        &\hspace{1cm}+\frac{\nabla'\psi(\rho^kx)\otimes\nabla'g(0)+\rho^k(\nabla'g(0)\cdot x')D^2_{x'}\psi(\rho^kx)}{\rho^{k\beta}}\\
        &\hspace{1cm}+\frac{g(0)}{\rho^{k\beta}}D^2_{x'}\psi(\rho^kx').
    \end{align*} 
    Hence, we can verify $\|h\|_{C^2(\Gamma_k)}\le C_3\tilde{\delta}$. By setting
    \[\tilde{\delta}=\min\left\{\frac{\delta_1}{5}, \frac{\delta_1}{C_2},\frac{\delta_1}{C_3} \right\},\]
    we can see that all assumptions of Lemma \ref{lem:osc} are satisfied. Therefore, there exist quadratic polynomials $P^\pm(x)$ such that $\|w^\pm-P^\pm\|_{L^\infty(\Omega_\rho^\pm)}\le\rho^{2+\beta}$, which implies
    \[ \left| \frac{u^\pm(\rho^kx)-P_k^\pm(\rho^kx)}{\rho^{k(2+\beta)}}-P^\pm(x) \right|\le\rho^{2+\beta},\quad x\in B_\rho, \]
    and
    \begin{equation}
    |u^\pm(x)-P_k^\pm(x)-\rho^{k(2+\beta)}P^\pm(\rho^{-k}x)|\le\rho^{(k+1)(2+\beta)},\quad x\in B_{\rho^{k+1}}.
    \end{equation}
    By setting
    \begin{equation} \label{eq:poly}
        P_{k+1}^\pm(x)= P_k^\pm(x)+\rho^{k(2+\beta)}P^\pm(\rho^{-k}x),
    \end{equation}
    we can verify that Claim is true. \par
    Since \eqref{eq:induction} and \eqref{eq:poly} imply that the coefficients of $P_k^\pm$ are Cauchy sequences, limit polynomials $P_\infty^\pm$ exist. By fixing $r\in(0,\rho]$ and choosing $m\in \mathbb{N}$ such that $\rho^{m+1}<r\le\rho^m$, we have
    \[ \|u^\pm-P_\infty^\pm\|_{L^\infty(\Omega_r^\pm)}\le \|u^\pm-P_m^\pm\|_{L^\infty(\Omega_r^\pm)}+\|P_m^\pm-P_\infty^\pm\|_{L^\infty(\Omega_r^\pm)}\le Cr^{2+\beta}. \]
\end{proof}

\begin{rem}
    Since all constants that appeared in the above proof are universal, we can argue for every $x_0\in\Gamma_{1/2}$. Combining this and the interior regularity result leads to Corollary \ref{cor:loc}. This technique can be found in for example \cite{CSCS} and \cite{SS14}.
\end{rem}

\end{document}